\documentclass{amsart}
\usepackage{import}
\usepackage{./preamble/Pakete}
\usepackage{./preamble/Befehle}
\providecommand{\setbuild}[2]{\left\{#1\,|\,#2\right\}}

\begin{document}

\title{Coherent Soergel theory}

\author{Jens Niklas Eberhardt}
\begin{abstract}
We introduce the \emph{Hecke $2$-category} of a reductive group $G$, whose Hom categories are coherent sheaves on fibre products of Bott--Samelson resolutions. We study two decategorifications of the Hecke $2$-category via $K$-theory and Hochschild homology, respectively, which give rise to the $K$-motivic Hecke category and a category of coherent sheaves on the multiplicative Steinberg stack. We compare the two decategorifications via a categorical Chern character and prove that they are equivalent via a derived refinement of Härterich's stratification of the identity fibres of Bott--Samelson resolutions. 

This yields an uncompleted version of work of Ben-Zvi and Nadler that compares $D$-modules on the Hecke stack with coherent sheaves on the Steinberg stack completed at the unipotent elements. We show how our results allow us to lift Soergel's Erweiterungssatz from pure objects to the whole Hecke category.
\end{abstract}
\maketitle
\setcounter{tocdepth}{1}
\tableofcontents

\section{Introduction}\label{sec:intro}

\subsection{Motivation}\label{sec:motivation}
Let $G$ be a reductive algebraic group with simply connected derived subgroup over an algebraically closed field $k$ of characteristic $0$. Let $B\supset T$ be a Borel subgroup and a maximal torus, $W$ the Weyl group and $\fh=\operatorname{Lie}(T)$.

\emph{Soergel theory} encapsulates combinatorial descriptions of geometric and representation theoretic categories associated to $G$ in terms of \emph{Soergel bimodules}, see \cite{Soe90,Soe92,Soe00,Soe07}.
For example, Soergel's \emph{Erweiterungssatz} shows that the global sections functor 
\[
\bH\colon D(B\backslash G/B)_\BS^{\mathrm{pure}}\xrightarrow{\ \sim\ }\SBim
\]
is an equivalence between \emph{pure} constructible sheaves on the Hecke stack and Soergel bimodules. The category of pure sheaves is the Karoubian closure of Bott--Samelson sheaves, and Soergel bimodules are their cohomology interpreted as graded modules over  $H^\bullet(B\backslash G/B)=\mathcal{O}(\fh\times_{\fh/W}\fh)$.

However, taking global sections does \emph{not} yield an equivalence on the level of triangulated/stable categories. For example, it conflates standard and costandard objects, and Soergel bimodules have extensions as $\mathcal{O}(\fh\times_{\fh/W}\fh)$-modules which the corresponding pure sheaves do not have.
The usual remedy is to pass to a kind of tilted (but non-geometric) version of the equivalence,
\[
K^b(\bH)\colon K^b\big(D(B\backslash G/B)_\BS^{\mathrm{pure}}\big)\xrightarrow{\ \sim\ }K^b(\SBim),
\]
which amounts to working with chain complexes of pure objects\footnote{The work of Soergel, Virk and Wendt~\cite{SW18,SVW18} shows that at least the source $K^b\big(D(B\backslash G/B)_\BS^{\mathrm{pure}}\big)$ has a natural description as the category $D^{\mathrm{mix}}(B\backslash G/B)_\BS$ of mixed motivic sheaves, see also~\cite{EK19,ES23}. } and Soergel bimodules, respectively.

In this article, we pursue the dream of finding the most natural and geometric incarnation of Soergel's Erweiterungssatz.

\subsection{Erweiterungssatz via the Chern character}\label{sec:introchern} Our construction is based on our earlier results on $K$-motives and $K$-theory Soergel bimodules~\cite{Ebe24b,EE26a,EE26b} as well as Ben-Zvi and Nadler's beautiful work on loop spaces, Langlands duality and potent categorical representations~\cite{BN07,BN13,BN25}.

Our first step is to replace equivariant cohomology by genuinely equivariant $K$-theory. This amounts to replacing Betti sheaves with the six functor formalism of genuinely equivariant $K$-motives. In~\cite{Ebe24b} we constructed a lift of Soergel's Erweiterungssatz to a global equivalence
\[
\bK\colon \DK_r(B\backslash G/B)_\BS^{\mathrm{pure}}\xrightarrow{\ \sim\ }\KSBim \subset \Coh(T\times_{T/W}T)
\]
between pure $K$-motives on $B\backslash G/B$ and \emph{$K$-theory Soergel bimodules}. These form the additive category of $\cO(T\times_{T/W}T)$-modules consisting of direct summands of finite sums of the $K$-theory of Bott--Samelson resolutions $\pi_x\colon Y_x=B\backslash\BS_x\to B\backslash G/B$ for expressions $x=(s_1,\dots,s_n)$,
\[
K^T_0(\BS_x)\otimes k=R\otimes_{R^{s_1}}\cdots\otimes_{R^{s_n}}R,\qquad R=\cO(T).
\]

This version of the Erweiterungssatz bundles together a whole range of theorems, one for each point $p\in T\times_{T/W}T$. For example, passing to a formal neighborhood of $(1,1)\in T\times_{T/W}T$ and applying the Atiyah--Segal completion theorem recovers (a periodic version of) Betti sheaves and the usual cohomological Soergel bimodules, see~\cite[Section~1.3]{Ebe24b}. But again, the functor $\bK$ is an equivalence only on pure objects. 

In a second step, we go beyond pure objects by replacing global sections with a categorical Chern character. Since $K$-theory is the \emph{universal localizing invariant}~\cite{BGT13}, it comes with a natural \emph{Dennis trace map}
\[
\tr\colon K(X)\to\HH(X)=\RG(\cL X,\cO_{\cL X})
\]
to Hochschild homology, which is the same as the coherent cohomology of the algebraic derived loop space $\cL X=X\times_{X\times X}X$~\cite{BFN10}.

The loop space of the Hecke stack is the \emph{Steinberg stack}
\[
\cL(B\backslash G/B)\simeq(\Gt\times_G\Gt)/G=\St_G/G,
\]
where $\Gt=G\times^BB$ is the multiplicative Grothendieck--Springer resolution~\cite{BN07}.
Moreover, taking eigenvalues with respect to the two Borel subgroups induces a map
\[
\chi\colon\St_G/G\to T\times_{T/W}T.
\]

We will see that the Dennis trace lifts to a functor, called the \emph{categorical Chern character},
\[
\Ch\colon\DK_r(B\backslash G/B)_\BS\longrightarrow\Coh\big(\cL(B\backslash G/B)\big)=\Coh(\St_G/G),
\]
which sends the Bott--Samelson $K$-motives $E_x=\pi_{x*}\un_{Y_x}$ to $S_x=\cL\pi_{x*}\cO_{\cL Y_x}$. We denote the Karoubian and the thick closure of the objects $S_x$ by $\LSBim\subset\Coh(\St_G/G)_\BS$, respectively, and call the former the category of \emph{loop Soergel bimodules}.

Our main result is the following.
\begin{theorem*}[Theorems~\ref{thm:Ch} and~\ref{thm:main}]
There is a commutative diagram
\[
\begin{tikzcd}[column sep=large,row sep=large]
\DK_r(B\backslash G/B)_\BS^{\mathrm{pure}}\arrow[r,"\Ch","\sim"']\arrow[d,hook] & \LSBim\arrow[r,"\chi_*","\sim"']\arrow[d,hook] & \KSBim\arrow[d,hook]\\
\DK_r(B\backslash G/B)_\BS\arrow[r,"\Ch","\sim"'] & \Coh(\St_G/G)_\BS\arrow[r,"\chi_*"] & \Coh(T\times_{T/W}T)
\end{tikzcd}
\]
whose rows compose to the functor $\bK$. The functor $\Ch$ is monoidal for convolution, $\cO(T\times_{T/W}T)$-linear and sends $E_x$ to $S_x$.
\end{theorem*}
In particular, $\Ch$ extends the $K$-theoretic Erweiterungssatz from pure objects to the whole $K$-motivic Hecke category.

\subsection{Completion}\label{sec:introcompletion}
Ben-Zvi and Nadler show that $D$-modules on $B\backslash G/B$ are equivalent to coherent sheaves on the Steinberg stack completed at the unipotent elements, equivariant for the circle and the dilation action of $\bG_m$, after inverting the equivariant parameter~\cite[Theorem~1.4]{BN13}, see also~\cite[Theorem~2.6]{BN07}. Theorem~\ref{thm:Ch} is an uncompleted, multiplicative version of this picture, without any circle actions,
\[
\begin{tikzcd}[column sep=large,row sep=large]
\Coh(\St_G/G)_\BS\arrow[d,squiggly] & \DK_r(B\backslash G/B)_\BS\arrow[l,"\Ch"',"\sim"]\arrow[d,squiggly]\\
\Coh(\St_u/G)^{S^1\rtimes\bG_m}_{\mathrm{loc}} & \cD_{\mathrm{coh}}(B\backslash G/B).\arrow[l,"\text{\cite{BN13}}"',"\sim"]
\end{tikzcd}
\]
On pure objects, the Chern character relates to Soergel's functor $\bH$ and its $K$-theoretic version $\bK$ as follows:
\[
\begin{tikzcd}[column sep=4.5em,row sep=large]
\LSBim\arrow[rr,bend left=16,"\chi_*\ (\text{Theorem~\ref{thm:main}})"] & \DK_r(B\backslash G/B)_\BS^{\mathrm{pure}}\arrow[l,"\Ch"',"\text{Theorem~\ref{thm:Ch}}"]\arrow[r,"\bK","\text{\cite{Ebe24b}}"']\arrow[d,squiggly] & \KSBim\arrow[d,squiggly]\\
& D(B\backslash G/B)_\BS^{\mathrm{pure}}\arrow[r,"\bH","\text{\cite{Soe90}}"'] & \SBim
\end{tikzcd}
\]
In both diagrams, all horizontal arrows are equivalences, and the squiggly arrows denote completion at $(1,1)\in T\times_{T/W}T$, which recovers periodic versions of the bottom rows, see~\cite[Section~1.7]{EE26b} and~\cite[Section~1.3]{Ebe24b}.

\subsection{Coherent Soergel theory}\label{sec:introcoherent}
A main theme of this article is the \emph{(de)cate\-gori\-fi\-ca\-tion} of Soergel bimodules in terms of coherent sheaves. As proposed in~\cite[Section~1.6.1]{Ebe24b} for $K$-theory Soergel bimodules, the $K$-motivic Hecke category has an immediate categorification by coherent sheaves on fibre products of Bott--Samelson resolutions. With $X=B\backslash G/B$ and derived fibre products, the dictionary is
\[
\begin{array}{rcl}
E_x&\rightsquigarrow&\Perf(Y_x)\\[2pt]
\Hom(E_x,E_y)&\rightsquigarrow&\Coh(Y_x\times_XY_y)\\[2pt]
\text{composition}&\rightsquigarrow&\text{convolution}\\[2pt]
\text{bimodule structure}&\rightsquigarrow&\text{twists by the line bundles }L_{\mu,\nu}\\[2pt]
\text{light leaves basis}&\rightsquigarrow&\text{stratification by H\"arterich's cells}\\[2pt]
E_{ss}\simeq E_s\oplus E_s&\rightsquigarrow&\text{semi-orthogonal decompositions}\\[2pt]
\vdots&&\vdots
\end{array}
\]
This yields the \emph{Hecke $2$-category} $\cE_\BS$. Its objects are the categories $\Perf(Y_x)$, viewed as modules over $\Perf(X)$ via $\pi_x^*$. Its $1$-morphisms are the $\Perf(X)$-linear exact functors, which are given by kernels in $\Coh(Y_x\times_XY_y)$~\cite{BNP17a}, and its $2$-morphisms are the morphisms of kernels. Composition is given by convolution. We see this as a form of \emph{coherent Soergel theory}, in analogy with the coherent Springer theory of~\cite{BCHN}.

The Hecke $2$-category $\cE_\BS$ decategorifies via $K$-theory to the $K$-motivic Hecke category and via Hochschild homology to loop Soergel bimodules. 
Some generators and relations of the Hecke category admit categorical lifts, for example the decomposition $E_{ss}\simeq E_s\oplus E_s$ lifts to Beilinson's semi-orthogonal decomposition~\cite{Bei78}, and in type $A_2$ the decomposition $E_{sts}\simeq\un_X\oplus E_s$ lifts to Orlov's blow-up formula~\cite{Orl92}. The decomposition $\un_X\star\un_X\simeq\un_X^{\oplus|W|}$ lifts to the semi-orthogonal decomposition of $\Perf(\pt/B)$ into $|W|$ copies of $\Perf(\pt/G)$ of Samokhin and van der Kallen~\cite[Theorem~1.2]{SvdK24}. It would be very interesting to understand which other generators and relations admit a lift.

\subsection{Comparison of decategorifications}
Our main technical result is that the Dennis trace map between the two decategorifications of the Hecke $2$-category $\cE_\BS$ is an equivalence.
\begin{theorem*}[Theorem~\ref{thm:trace} and Lemma~\ref{lem:concat}]
Let $x,y$ be expressions and $Z_{xy}=Y_x\times_XY_y$. Then the Dennis trace map yields an equivalence
\[
\tr\colon K(\Coh(Z_{xy}))\otimes_{K(k)}k\longrightarrow\HH(\Coh(Z_{xy})).
\]
\end{theorem*}

In general, the Dennis trace is far from being an equivalence. For example, for a smooth projective curve $C$ we have $K_0(C)=\bZ\oplus\operatorname{Pic}(C)$, while $\HH_0(C)=H^0(C,\cO)\oplus H^1(C,\Omega^1)$.
We will use that the spaces $Z_{xy}$ admit an affine stratification induced by a Bia\l{}ynicki-Birula decomposition which is shown in the work of H\"arterich~\cite[Proposition~2.1]{Hae04}. In fact, we will need a stronger form of stratification, since we want to decompose the category $\Coh(Z_{xy})$ itself. A weight argument shows that the twists of the structure sheaf of each cell form an exceptional collection.

More precisely, let $z=xy^{\op}=(s_1,\dots,s_n)$. Then $Z_{xy}$ is the quotient by $B$ of the derived fibre $F_z$ of $\BS_z\to G/B$ over the base point, which in general is not classical. A dominant regular cocharacter of $T$ cuts $\BS_z$ into attracting cells $A_e$, which are affine spaces indexed by the subexpressions $e\in\{0,1\}^n$. The fibre $F_z$ is the union of the cells $A_e$ with $e\in\Sigma_z=\{e\in\{0,1\}^n\mid z^e=1\}$, and it does not meet the other cells.

\begin{theorem*}[Theorem~\ref{thm:theta}]
The quotients $B\backslash A_e$, $e\in\Sigma_z$, form a stratification of $Z_{xy}$, and $\Coh(Z_{xy})$ has a filtration by thick subcategories indexed by $\Sigma_z$, whose subquotients are generated by the full exceptional collections $\cO_{A_e}\otimes k_\mu$, $\mu\in X^*(T)$.
\end{theorem*}

This should be compared with Libedinsky's light leaves basis of the morphisms between the Bott--Samelson bimodules of $x$ and $y$~\cite{Lib08}, which has the same index set $\Sigma_z$.

\subsection{Examples}\label{sec:introexamples}
For $G=T$, the Hecke stack is $X=\pt/T$, and the Hecke $2$-category has a single object $\Perf(\pt/T)$, with endomorphisms $\Rep(T)$. Its two decategorifications are
\[
K_0(\Rep(T))\otimes k=k[X^*(T)]=R\text{ and }\HH(\Rep(T))=\cO(\cL(\pt/T))=\cO(T),
\]
and the Dennis trace is simply the character map. Here $\cL(\pt/T)\simeq T\times\pt/T$, and $\Coh(\cL(\pt/T))_\BS$ is the thick subcategory generated by the structure sheaf, which consists of the perfect complexes on $T$ with trivial $T$-action. So the Chern character is the equivalence
\[
\Ch\colon\DK_r(\pt/T)_\BS=\Perf(R)\xrightarrow{\ \sim\ }\Perf(\cO(T))=\Coh(\cL(\pt/T))_\BS
\]
induced by the character map.

For $G=\mathrm{SL}_2$, the Steinberg stack $\St_G/G$ has two components, the diagonal and the closure $\St'$ of the locus where the two Borel subgroups differ, which meet in a divisor $D$. The Chern character sends $E_s=\un_X$ to $S_s=\cO_{\St_G/G}$ and, for the inclusion $j$ of the open Bruhat cell, the standard and costandard objects $j_!\un$ and $j_*\un$ to $\cO_{\St'}(-D)$ and $\cO_{\St'}$. Both are sent to the bimodule $R_s$ by $\chi_*$, so Soergel's functor does not distinguish them.
\subsection{Relation to other work and outlook}\label{sec:otherwork}
\begin{enumerate}[wide, labelwidth=!, labelindent=0pt]
\item \emph{Coherent Springer theory.} Our approach is inspired by the coherent Springer theory of Ben-Zvi, Chen, Helm and Nadler~\cite{BCHN}, who show that the Dennis trace map of the Steinberg stack is an isomorphism, using semi-orthogonal decompositions which rely on Bezrukavnikov's equivalence~\cite{Bez16}, see~\cite[Corollary~2.26]{BCHN}. For Bott--Samelson resolutions, we prove the analogous statement directly.
\item \emph{Monodromic Hecke categories.}\label{item:monodromic} Monodromic sheaves and their Soergel theory were developed in~\cite{BY13,BR20,Gou22,Tay23,Ete24,EE26b}. Combining~\cite{Tay23,Ebe24b,EE26b} with Theorem~\ref{thm:main} gives equivalences
\[
\operatorname{D}_c(U^\vee\backslash G^\vee/U^\vee)_{\mathrm{mon}}\simeq\DK_r(B\backslash G/B)_\BS\simeq\Coh(\St_G/G)_\BS
\]
with the universal monodromic Hecke category of the dual group, for rational coefficients. Dhillon and Taylor identify its affine version with ind-coherent sheaves on $\St_G/G$~\cite{DT25}, and we expect Theorem~\ref{thm:main} to be the restriction of their equivalence.
\item \emph{Potent $D$-modules.} Ben-Zvi and Nadler's potent Hecke category of cyclic sheaves on $\St_G/G$ is a cyclic homology version of the $K$-motivic Hecke category, and their potent Langlands duality predicts that it is equivalent to the universal Hecke category of the dual group~\cite[Section~2.4.2, Conjecture~2.5.7]{BN25}. By~\ref{item:monodromic}, Theorem~\ref{thm:main} gives a version of this for the Bott--Samelson part, without circle action.
\item \emph{Horizontal trace.} Taking the traces of all endomorphisms $F$ of objects $x$ of $\cE_\BS$, and not only of the identities, leads to the horizontal trace $\hTr(\cE_\BS)$, with classes $[x,F]$. Using~\cite[Theorem~3.23]{BCHN}, we expect that
\[
\hTr(\cE_\BS)\simeq\Coh(\St_G/G),\qquad[x,\pi_x^*L_{\mu,\nu}\otimes-]\longmapsto S_x\otimes\cO(\mu,\nu),
\]
where $\cO(\mu,\nu)$ is the pullback of $L_{\mu,\nu}$ along $\St_G/G=\cL X\to X$. This is a coherent version of the affine Hecke category of the dual group~\cite{DT25}.
\item \emph{Finite and $p$-adic groups.} Eteve shows that the categorical trace of Frobenius on the free monodromic Hecke category of $G^\vee$ is $\operatorname{D}(\Rep G^\vee(\mathbb F_q))$~\cite[Theorem~6.1.1]{Ete24}, and that for split $G^\vee$ Frobenius acts on completed $K$-theory Soergel bimodules through the Adams operation $\psi^q$~\cite[Lemma~3.8.14]{Ete25}. With Theorem~\ref{thm:main}, this suggests a coherent description
\[
\operatorname{D}(\Rep G^\vee(\mathbb F_q))\simeq\Tr(\psi^q,\Coh(\St_G/G)_\BS),
\]
where $\psi^q$ is induced by the $q$-th power map of $G$. For all of $\Coh(\St_G/G)$, the twisted trace should be coherent sheaves on the stack $\{(g,h)\mid hgh^{-1}=g^q\}/G$ of tame parameters, which Zhu's tame local Langlands correspondence identifies with tame sheaves on the Kottwitz stack $\mathrm{Isoc}_{G^\vee}$~\cite[Theorem~1.6]{Zhu25}, containing the depth-zero representations of $G^\vee(F)$ for a local field $F$ with residue field $\mathbb F_q$.
\item \emph{Standard objects.} We expect that $\Ch$ sends standard and costandard objects to multiplicative analogues of the braid group kernels of Bezrukavnikov and Riche~\cite{BR12}, see also~\cite{Dod11}.
\item \emph{All $K$-motives.} We expect a Chern character from all geometric $K$-motives on a stack $X$ to $\Coh(\cL X)$, which requires $K$-motives that are not $\bA^1$-invariant~\cite{AI22}, compare~\cite{TV15,HSS17}.
\end{enumerate}

\subsection{Conventions}\label{sec:conventions}
Throughout, $k$ is an algebraically closed field of characteristic $0$, $G$ is a connected reductive group over $k$ with simply connected derived subgroup. All categories are $\infty$-categories and all functors are derived. Let $\Catp_k$ be the closed symmetric monoidal category of small, stable, idempotent complete $k$-linear categories and exact functors~\cite{BGT14}.

By a stack we mean a derived algebraic stack of finite type over $k$ with bounded structure sheaf, which is QCA in the sense of~\cite{DG13} and perfect in the sense of~\cite{BFN10}. These form the category $\Stk$. We call a stack \emph{linearly reductive} if its classical truncation is a quotient $M/H$ of a quasi-projective scheme $M$ by a linearly reductive group $H$ which acts through an equivariant locally closed embedding $M\subset\bP(V)$. They are tame in the sense of~\cite{Hoy20} and form a full subcategory $\Stk^{\lr}\subset\Stk$. A map $f\colon Y\to X$ in $\Stk^{\lr}$ is \emph{quasi-projective} if it factors as an immersion into $\bP(V)$ over $X$ for a vector bundle $V$ on $X$, followed by the projection. Since linearly reductive stacks have the resolution property, quasi-projective maps are closed under composition by~\cite[Lemma~2.13]{Hoy17}. We denote by $\Stk^{\lr,\qp}\subset\Stk^{\lr}$ the subcategory with the same objects and quasi-projective maps as morphisms.

All fibre products are derived.
We write $\Perf$, $\Coh$, $\QCoh$ and $\IndCoh$ for the categories of perfect, bounded coherent, quasi-coherent and ind-coherent sheaves, respectively.
\subsection*{Acknowledgements}
We thank Arnaud Eteve for helpful discussions and Alexander Samokhin for pointing out~\cite{SvdK24}. Large language models were used for literature research, for iterating on the arguments in Section~\ref{sec:fibre}, for writing out the standard arguments in Section~\ref{sec:trace}, and for general polish. All arguments were checked by the author, who takes full responsibility for the content. 
\section{Stratification of identity fibres}\label{sec:fibre}
In this section, we stratify the identity fibre $F_z$ of a Bott--Samelson map by H\"arterich's cells, and show that the induced filtration of $\Coh(B\backslash F_z)$ has subquotients generated by full exceptional collections.

\subsection{Bott--Samelson varieties}\label{sec:bsvar}
Let $B\subset G$ be a Borel subgroup with unipotent radical $U$, $T\subset B$ a maximal torus and $W$ the Weyl group. We write $\Phi^+$ for the set of roots of $T$ on $\operatorname{Lie}U$. For a simple reflection $s$, let $P_s\supset B$ be the minimal parabolic subgroup and $\dot s\in N_G(T)$ a lift of $s$. We put $R=k[X^*(T)]=\cO(T)$, with basis $e^\mu$ for $\mu\in X^*(T)$, and we write $k_\mu$ for the corresponding representation of $B$.

An \emph{expression} is a finite sequence $z=(s_1,\dots,s_n)$ of simple reflections. We write $z^{\op}=(s_n,\dots,s_1)$ for the reversed expression and $zz'$ for concatenation. For $e\in\{0,1\}^n$ we put $z^e=s_1^{e_1}\cdots s_n^{e_n}\in W$, and we let
\[
\Sigma_z=\{e\in\{0,1\}^n\mid z^e=1\}.
\]
The \emph{Bott--Samelson variety} of $z$ and its multiplication map are
\[
\BS_z=P_{s_1}\times^B\cdots\times^BP_{s_n}/B,\qquad m_z[p_1,\dots,p_n]=p_1\cdots p_nB.
\]
The group $B$ acts on $\BS_z$ by left multiplication on $p_1$, and $m_z\colon\BS_z\to G/B$ is $B$-equivariant. We call the derived fibre
\[
F_z=\BS_z\times_{G/B}\{B\}
\]
of $m_z$ over the base point the \emph{identity fibre}. It carries an action of $B$, and in general it is not classical. We write $F^{\cl}_z$ for its classical truncation. Here and in the following, locally closed subsets carry their reduced structure.

The identity fibres describe the fibre products of Bott--Samelson varieties over $G/B$.
\begin{lemma}\label{lem:concat}
For expressions $x,y$, there is a $B$-equivariant equivalence of derived schemes $\BS_x\times_{G/B}\BS_y\simeq F_{xy^{\op}}$.
\end{lemma}

\begin{proof}
Let $x=(s_1,\dots,s_k)$ and $y=(s'_1,\dots,s'_r)$. Consider the map
\begin{multline*}
(P_{s_1}\times^B\cdots\times^BP_{s_k})\times_G(P_{s'_1}\times^B\cdots\times^BP_{s'_r})\\
\longrightarrow(P_{s_1}\times^B\cdots\times^BP_{s_k}\times^BP_{s'_r}\times^B\cdots\times^BP_{s'_1})\times_G\{1\},
\end{multline*}
\[
([p_1,\dots,p_k],[p'_1,\dots,p'_r])\longmapsto[p_1,\dots,p_k,p_r'^{-1},\dots,p_1'^{-1}],
\]
where the fibre products are taken along the multiplication maps to $G$. It is invariant under the diagonal action of $B$ from the right on $p_k$ and $p'_r$, and induces an equivalence from the quotient by this action, which is $\BS_x\times_{G/B}\BS_y$, to the target, which is $F_{xy^{\op}}$.
\end{proof}

\subsection{H\"arterich's cells}\label{sec:cells}
Fix a dominant regular cocharacter $\lambda$ of $T$ and let $\bG_m$ act via $\lambda$ on all $T$-varieties. For any $\Gm$-representation we write $V=V_+\oplus V_0\oplus V_-$ for the decomposition in positive, zero and negative weights, and similarly for $V_{\leq n}$, and so on. For complexes, we use the weights of their cohomology.
The $\Gm$-fixed points of $\BS_z$ are
\[(\BS_z)^{\Gm}=\setbuild{e=[\dot s_1^{e_1},\dots,\dot s_n^{e_n}]}{e\in\{0,1\}^n}.\] We denote by $A_e\subset\BS_z$ the \emph{attracting cell} of the fixed point $e$.
 We will need the following statements.
\begin{proposition}[{\cite{Hae04}}]\label{prop:haerterich}
\begin{enumerate}
\item The cell $A_e$ is a $B$-stable affine space with $A_e\cong T_eA_e=(T_e\BS_z)_+$.
\item The cells $A_e$ for $e\in\Sigma_z$ give a filtration of $F^{\cl}_z$ by closed subsets \[ F_{\le j}=A_{e_1}\cup\dots\cup A_{e_j}\subset F^{\cl}_z\] for an appropriate ordering $\Sigma_z=\{e_1,\dots,e_m\}$.
\end{enumerate}
\end{proposition}

\subsection{Exceptional collections from contracting cells}\label{sec:contracting}
We will see that the attracting cells $A_e$ give rise to exceptional collections. For this we prove a more general statement. For a derived scheme $Y$ with an action of $B$ and a closed $B$-stable subscheme $A$, we denote by $\Coh_A(B\backslash Y)$ the category of coherent complexes on $B\backslash Y$ supported on $B\backslash A$. We will make use of the following standard definition.
\begin{definition}\label{def:exc}
Let $(I,\le)$ be a partially ordered set. We say that objects $P_a$, $a\in I$, of a $k$-linear triangulated category $\cC$ form a \emph{full exceptional collection} if they generate $\cC$ under shifts and cones, and
\[
\Ext^q_\cC(P_a,P_b)=\begin{cases}k&\text{if }a=b\text{ and }q=0,\\0&\text{if }a=b\text{ and }q\neq0,\\0&\text{if }a\not\le b.\end{cases}
\]
\end{definition}
We order $X^*(T)$ by $\mu\preceq\nu$ if $\mu=\nu$ or $\langle\mu,\lambda\rangle<\langle\nu,\lambda\rangle$.
\begin{theorem}\label{thm:exc}
Let $Y$ be a quasi-projective quasi-smooth derived scheme with an action of $B$, and let $i\colon A\to Y$ be the inclusion of a closed $B$-stable subscheme. Assume:
\begin{enumerate}[label=\textup{(\alph*)}]
\item The scheme $A$ is $\Gm$-equivariantly isomorphic to its tangent space $T_eA$ at a $T$-fixed point $e$, and $T_eA=(T_eA)_+$.
\item The fibre $L_{A/Y,e}$ of the relative cotangent complex at $e$ satisfies $L_{A/Y,e}=(L_{A/Y,e})_+$.
\end{enumerate}
Then the objects $\cO_A\otimes k_\mu$, $\mu\in X^*(T)$, form a full exceptional collection in $\Coh_A(B\backslash Y)$ with respect to $\preceq$.
\end{theorem}
Condition (a) says that $A$ is an affine space which $\lambda$ contracts to $e$. Condition (b) says that $\lambda$ repels the normal directions of $A$ in $Y$, including the derived ones. The proof rests on the following two weight estimates.
\begin{lemma}\label{lem:cellweights}
Under the assumptions of Theorem~\ref{thm:exc}, the following holds.
\begin{enumerate}
\item The ring $\cO(A)$ is concentrated in weights $\le0$, and $\cO(A)_0=k$.
\item Let $E$ be a $\Gm$-equivariant perfect complex on $A$ whose fibre $E_e$ at $e$ is concentrated in weights $\le w$. Then $\Gamma(A,E)$ is concentrated in weights $\le w$.
\end{enumerate}
\end{lemma}

\begin{proof}
Abbreviate $V=T_eA$. Then $V=V_+$ by assumption, and hence $V^\vee=V^\vee_-$. Since $\cO(A)=\Sym(V^\vee)$ by (a), we get $\cO(A)=k\oplus\cO(A)_{<0}$, which proves (1).

For (2), let $M=\Gamma(A,E)$. Since $E$ is perfect, the cohomology of $M$ consists of finitely many finitely generated graded $\cO(A)$-modules, so by (1) there is a maximal weight $v$ of the cohomology of $M$. Since $\cO(A)$ is concentrated in weights $\le0$, $M_{\le v}\subset M$ is a quasi-isomorphism. Using the Koszul resolution $\cO(A)\otimes\Lambda^\bullet V^\vee$ of $k=\cO(A)/\cO(A)_{<0}$, we obtain
\[
E_e\simeq M_{\le v}\otimes_{\cO(A)}\big(\cO(A)\otimes\Lambda^\bullet V^\vee\big)=M_{\le v}\otimes\Lambda^\bullet V^\vee.
\]
Since all weights of $V^\vee$ are negative, this implies that $(E_e)_v\simeq M_v$. Hence $v$ is also a weight of the cohomology of $E_e$, so $v\le w$, and $M$ is concentrated in weights $\le w$.
\end{proof}
\begin{lemma}\label{lem:contract}
Under the assumptions of Theorem~\ref{thm:exc}, the parts of weight $w\ge0$ of the extension groups are
\[
\Ext^q_Y(i_*\cO_A,i_*\cO_A)_w=\begin{cases}
    k, &\text{ for }q=w=0,\\
    0, &\text{ otherwise.}
\end{cases}
\]
\end{lemma}
\begin{proof}
Let $L=L_{A/Y}$. It is perfect of Tor-amplitude $[-2,-1]$, since $A$ is smooth, $Y$ is quasi-smooth and $i$ is a closed immersion. By adjunction,
\[
\Ext^q_Y(i_*\cO_A,i_*\cO_A)=\Ext^q_A(i^*i_*\cO_A,\cO_A).
\]
The complex $i^*i_*\cO_A$ has a natural, hence $\Gm$-equivariant, complete filtration $F^\bullet$ with graded pieces $\Sym^nL$, $n\ge0$. Namely, for an affine open $V\subset Y$, put $S=\cO(V)$ and $S'=\cO(A\cap V)$. Then the sections of $i^*i_*\cO_A$ over $A\cap V$ are $S'\otimes_SS'$. Since $S$ and $S'$ are connective and $\pi_0S\to\pi_0S'$ is surjective, $S'\otimes_SS'$ has a natural complete filtration with graded pieces $\Sym^n_{S'}(L_{S'/S})$, the Hodge filtration of~\cite[Theorem~8.1 and its proof]{Ant25}. This needs no assumption on $L_{S'/S}$, and these filtrations glue. This is the derived version of Quillen's fundamental spectral sequence~\cite[Theorem~6.3]{Qui70}.

Since $\Sym^nL$ lies in degrees $\le-n$ and the filtration is complete, also $F^n$ lies in degrees $\le-n$. So $\Ext^{q-1}_A(F^{q+1},\cO_A)$ and $\Ext^q_A(F^{q+1},\cO_A)$ vanish, and $\Ext^q_A(i^*i_*\cO_A,\cO_A)=\Ext^q_A(i^*i_*\cO_A/F^{q+1},\cO_A)$ has a finite filtration whose subquotients are subquotients of the groups
\[
\Ext^q_A(\Sym^nL,\cO_A)=H^q\Gamma\big(A,(\Sym^nL)^\vee\big),\qquad0\le n\le q.
\]
By (b), the fibre $(\Sym^nL_e)^\vee$ of $(\Sym^nL)^\vee$ at $e$ is concentrated in weights $\le-n$, and hence so is this group by Lemma~\ref{lem:cellweights}(2). For $n=0$, the group is $\cO(A)$ for $q=0$ and vanishes otherwise, and $\cO(A)_0=k$ by Lemma~\ref{lem:cellweights}(1). The statement follows.
\end{proof}

\begin{proof}[Proof of Theorem~\ref{thm:exc}]
The objects of $\Coh_A(B\backslash Y)$ have finite filtrations with subquotients pushed forward from $\Coh(B\backslash A)=\Perf(B\backslash A)$. Since $A$ is affine, the latter is generated by $B$-equivariant vector bundles $E$ on $A$. By (a), the ideal $\fm$ of $e$ is $\cO(A)_{<0}$. So by graded Nakayama, lifting a weight basis of $E_e=E/\fm E$ to sections of the same weights gives a basis of $E$. The basis elements of weight $\ge w$ generate the same subsheaf $E_{\ge w}$ as all sections of weight $\ge w$. So $E_{\ge w}$ is $B$-stable, since $U$ raises weights, and $E_{\ge w}/E_{>w}\cong\cO_A\otimes(E_e)_w$.

Let $M^q=\Ext^q_Y(i_*\cO_A,i_*\cO_A)\otimes k_{\nu-\mu}$. Taking derived $B$-invariants, we obtain the spectral sequence
\[
E_2^{p,q}=H^p(B,M^q)\Rightarrow\Ext^{p+q}_{B\backslash Y}(\cO_A\otimes k_\mu,\cO_A\otimes k_\nu).
\]
If $\mu=\nu$ or $\mu\npreceq\nu$, then $\langle\mu,\lambda\rangle\ge\langle\nu,\lambda\rangle$, so $M^q$ is concentrated in weights $\le0$ by Lemma~\ref{lem:contract}. By~\cite[II.4.10(b)]{Jan03}, $H^p(B,M^q)\neq0$ only if $M^q$ has a $T$-weight in $\mathbb N\Phi^+$ of height $\ge p$. As $\lambda$ is dominant regular, the only element of $\mathbb N\Phi^+$ which does not pair positively with $\lambda$ is $0$. So $E_2^{p,q}=0$ for $p>0$. Moreover, $E_2^{0,q}$ lies in the $T$-invariants of $M^q$. By Lemma~\ref{lem:contract}, the part of weight $0$ of $M^q$ is $0$ for $q\neq0$, and contained in the line $k\cdot\id\otimes k_{\nu-\mu}$ of $T$-weight $\nu-\mu$ for $q=0$. So $E_2^{0,q}=0$, unless $q=0$ and $\mu=\nu$, and $E_2^{0,0}=k\cdot\id$ for $\mu=\nu$.
\end{proof}

\subsection{The stratification}\label{sec:thetastatement}
For $j=0,\dots,m$, let $\cC_j\subset\Coh(B\backslash F_z)$ consist of the complexes supported on $B\backslash F_{\le j}$. This gives a filtration
\[
0=\cC_0\subset\cC_1\subset\dots\subset\cC_m=\Coh(B\backslash F_z)
\]
by thick subcategories, whose subquotients we now describe.

\begin{theorem}\label{thm:theta}
Let $1\le j\le m$, put $e=e_j$, $A=A_e$ and $U_j=F_z\setminus F_{\le j-1}$. Then the closed subscheme $A\subset U_j$ satisfies conditions (a) and (b) of Theorem~\ref{thm:exc}, and restriction is an equivalence $\cC_j/\cC_{j-1}\simeq\Coh_A(B\backslash U_j)$ up to idempotent completion. In particular, the objects $\cO_A\otimes k_\mu$, $\mu\in X^*(T)$, form a full exceptional collection of $\cC_j/\cC_{j-1}$ with respect to $\preceq$.
\end{theorem}

\begin{proof}
The subscheme $A\subset U_j$ is closed by Proposition~\ref{prop:haerterich}. Note that $U_j$ is an open subscheme of $F_z$, so it is quasi-projective and quasi-smooth. Condition (a) holds by Proposition~\ref{prop:haerterich}(1), since $A$ is $\lambda$-equivariantly isomorphic to $T_eA$ by Bia{\l}ynicki-Birula~\cite{BB73}.

For (b), we compute the relative cotangent complex using the diagram
\[
\begin{tikzcd}
A\arrow[r,"i"] & U_j\arrow[r,hook] & F_z\arrow[r]\arrow[d]\arrow[dr,phantom,"\lrcorner",very near start] & \BS_z\arrow[d,"m_z"]\\
& & \pt\arrow[r,"B"'] & G/B
\end{tikzcd}
\]
whose square is Cartesian. Since $U_j\subset F_z$ is open, $L_{A/U_j}=L_{A/F_z}$. The composite $A\to F_z\to\BS_z$ gives a triangle
\[
\begin{tikzcd}
L_{F_z/\BS_z}|_A\arrow[r]\arrow[d,"\wr"'] & L_{A/\BS_z}\arrow[r]\arrow[d,"\wr"] & L_{A/F_z}\\
T_B^\vee(G/B)\otimes\cO_A[1] & N_A^\vee[1] &
\end{tikzcd}
\]
Here the left identification is base change along the Cartesian square, since $L_{\pt/(G/B)}=T_B^\vee(G/B)[1]$, and the right one holds since $A\subset\BS_z$ is a smooth locally closed subvariety with normal bundle $N_A$. So at $e$ there is a triangle
\[
N^\vee[1]\longrightarrow L_{A/U_j,e}\longrightarrow T_B^\vee(G/B)[2],\qquad N=T_e\BS_z/T_eA.
\]

It remains to determine the weights. The weights of $T_B(G/B)=\fg/\fb$ are the negative roots, so $T_B(G/B)=T_B(G/B)_-$. Moreover, $(T_e\BS_z)_0=0$, since $e$ is an isolated fixed point of $\lambda$, and so $N=(T_e\BS_z)_-$ by Proposition~\ref{prop:haerterich}(1). Since dualizing exchanges positive and negative weights, it follows that $L_{A/U_j,e}=(L_{A/U_j,e})_+$. So (b) holds, and the objects $\cO_A\otimes k_\mu$ form a full exceptional collection of $\Coh_A(B\backslash U_j)$ by Theorem~\ref{thm:exc}.

Finally, we identify the quotient. By the localization theorem for coherent complexes with supports~\cite{DG13,Ne92}, restriction induces a fully faithful functor from the Verdier quotient $\cC_j/\cC_{j-1}$ to $\Coh_A(B\backslash U_j)$, which is an equivalence up to idempotent completion.
\end{proof}

\begin{remark}[$\Theta$-strata]\label{rem:theta}
In the language of Halpern-Leistner~\cite{HL20}, one should be able to show that conditions (a) and (b) of Theorem~\ref{thm:exc} mean that $B\backslash A\to B\backslash Y$ is a derived $\Theta$-stratum with center $\pt/T$. In particular, the cells $A_e$, $e\in\Sigma_z$, should give a stratification of $B\backslash F_z$ by derived $\Theta$-strata, and Theorems~\ref{thm:exc} and~\ref{thm:theta} should also follow from his structure theorem~\cite[Theorem~2.2.2]{HL20}.
\end{remark}

\section{The trace theorem}\label{sec:trace}
In this section, we deduce by a standard induction argument from Theorem~\ref{thm:theta} that the Dennis trace map from reduced $K$-theory to Hochschild homology is an equivalence for coherent sheaves on the quotient $B\backslash F_z$ of the identity fibre.

\subsection{\texorpdfstring{$K$}{K}-theory and Hochschild homology}\label{sec:KHH}
For $\cC\in\Catp_k$, we write $K(\cC)$ for its nonconnective $K$-theory spectrum, which is a module over $K(k)$, and $\HH(\cC)$ for its Hochschild homology over $k$. We also denote by $K_r(\cC)=K(\cC)\otimes_{K(k)}k$ the \emph{reduced $K$-theory} of $\cC$.

The functors $K$, $K_r$ and $\HH$ are localizing invariants. That is, they send Verdier sequences to cofibre sequences, and they commute with filtered colimits, see~\cite{BGT13}. In particular, they are additive for semi-orthogonal decompositions. Moreover, they are lax symmetric monoidal, see~\cite{BGT14}.

The \emph{Dennis trace map} $\tr\colon K\to\HH$ is a lax symmetric monoidal natural transformation. Since $\HH(k)=k$, it factors through reduced $K$-theory. So we obtain a map $K_r\to\HH$, which we also denote by $\tr$.

We now give a criterion for the Dennis trace map to be an equivalence, in terms of full exceptional collections, see Definition~\ref{def:exc}.

\begin{lemma}\label{lem:exc}
Let $\cC\in\Catp_k$ have a full exceptional collection $P_a$, $a\in I$, indexed by a partially ordered set $I$. Then the inclusions $\Perf(k)\simeq\langle P_a\rangle\to\cC$ induce equivalences
\[
\bigoplus_{a\in I}K(k)\xrightarrow{\ \sim\ }K(\cC),\qquad\bigoplus_{a\in I}k\xrightarrow{\ \sim\ }\HH(\cC).
\]
Under these identifications $\tr\colon K(\cC)\otimes_{K(k)}k\to\HH(\cC)$ is the identity on each summand.
\end{lemma}

\begin{proof}
This follows from additivity for the thick subcategories generated by finitely many $P_a$ and passage to the filtered colimit, compare~\cite[Remark~2.8(2)]{BCHN}, since $\tr$ is the identity on $\Perf(k)$.
\end{proof}

We extend this to finite filtrations as follows.
\begin{proposition}\label{prop:filtr}
Let $\cC\in\Catp_k$ have a finite chain of thick subcategories $0=\cC_0\subset\cC_1\subset\dots\subset\cC_m=\cC$ such that each quotient $\cC_j/\cC_{j-1}$ has a full exceptional collection. Then the Dennis trace map $K_r(\cC)\to\HH(\cC)$ is an equivalence of complexes concentrated in degree $0$.
\end{proposition}

\begin{proof}
This follows by induction on $j$: the Dennis trace maps the long exact sequence of $K_r$ for $\cC_{j-1}\subset\cC_j$ to that of $\HH$, the maps on the quotient terms are equivalences by Lemma~\ref{lem:exc}, and one applies the five lemma.
\end{proof}

\subsection{The identity fibre}\label{sec:prooftrace}
Applying this to the identity fibre $F_z$ of the Bott--Samelson resolution and using Theorem~\ref{thm:theta}, we obtain our main technical result. Here, tensoring with the characters $k_\mu$, pulled back along $B\backslash F_z\to\pt/B$, makes $K_r(\Coh(B\backslash F_z))$ and $\HH(\Coh(B\backslash F_z))$ into $R$-modules, and the Dennis trace map is $R$-linear.

\begin{theorem}[Trace theorem]\label{thm:trace}
For every expression $z$, the Dennis trace map
\[
\tr\colon K_r(\Coh(B\backslash F_z))\longrightarrow\HH(\Coh(B\backslash F_z))
\]
is an equivalence. Both are free $R$-modules of rank $|\Sigma_z|$, concentrated in degree $0$.
\end{theorem}

\begin{proof}
Apply Proposition~\ref{prop:filtr} to the filtration of Theorem~\ref{thm:theta}. Twisting by $k_\nu$ permutes the generators $\cO_{A_{e_j}}\otimes k_\mu$ of the subquotients, so by Lemma~\ref{lem:exc} each subquotient contributes a free $R$-module of rank one, generated by $[\cO_{A_{e_j}}]$.
\end{proof}

\section{The categorical Chern character}\label{sec:chern}
In this section, we construct the categorical Chern character in the general setting of Springer data, that is, families of proper maps to a smooth stack. To such a datum we associate a $2$-category, whose Hom categories are the categories of coherent sheaves on the fibre products of these maps. We decategorify it in two ways, using $K$-theory and using Hochschild homology. The first yields the Springer $K$-motives of~\cite{Ebe24a}, and the second the coherent Springer sheaves of~\cite{BCHN}. The Dennis trace map from $K$-theory to Hochschild homology then induces the categorical Chern character between them.

\subsection{\texorpdfstring{$K$}{K}-motives}\label{sec:Kmot}
For a linearly reductive stack $Z\in\Stk^{\lr}$, see Section~\ref{sec:conventions}, let $\mathrm{SH}(Z)$ be the genuine equivariant stable motivic homotopy category of Hoyois~\cite{Hoy17}, and let $\mathrm{KGL}_Z\in\mathrm{SH}(Z)$ be the $E_\infty$-algebra which represents homotopy $K$-theory, see~\cite[Theorem~1.7]{Hoy20}. The category of \emph{$K$-motives} on $Z$ is
\[
\DK(Z)=\Mod_{\mathrm{KGL}_Z}\big(\mathrm{SH}(Z)\big).
\]

The main feature of $K$-motives is that they compute algebraic $K$-theory and $G$-theory, in the same way as constructible sheaves compute cohomology and Borel--Moore homology. This uses the six functor formalism for $K$-motives on $\Stk^{\lr,\qp}$, see~\cite{Hoy17}.

For a stack $Z$, we write $G(Z)=K(\Coh(Z))$. For example, let $X\in\Stk^{\lr}$, let $\pi_i\colon Y_i\to X$, $i=1,2$, be proper maps in $\Stk^{\lr,\qp}$ from smooth stacks $Y_i$, and put $Z_{12}=Y_1\times_XY_2$. Then there is an equivalence of spectra
\[
\Map_{\DK(X)}(\pi_{1*}\un,\pi_{2*}\un)\simeq G(Z_{12}),
\]
see~\cite[Proposition~3.7]{Ebe24a} and~\cite[Remark~5.7]{Hoy20}. Note that $Z_{12}$ may be derived, but its $G$-theory agrees with that of its classical truncation.

For our purposes, the higher $K$-theory of the base field $k$ plays no role. Since all mapping spectra in $\DK(Z)$ are $K(k)$-modules, we can remove it by base change along $K(k)\to\bZ\to k$. That is, we pass to the Lurie tensor product
\[
\DK_r(Z)=\DK(Z)\otimes_{\Mod_{K(k)}}\Mod_k,
\]
which we call the category of \emph{reduced $K$-motives}, see~\cite[Section~2.3]{Ebe24a}. Accordingly, the above equivalence becomes
\begin{equation}\label{eq:Kmot}
\Map_{\DK_r(X)}(\pi_{1*}\un,\pi_{2*}\un)\simeq G(Z_{12})\otimes_{K(k)}k.
\end{equation}
For a third such map $\pi_3\colon Y_3\to X$, these equivalences take composition on $\pi_0$ to the convolution product $G_0(Z_{12})\otimes G_0(Z_{23})\to G_0(Z_{13})$, tensored with $k$, which is defined with the refined Gysin map along the diagonal of $Y_2$.

In many examples, the right-hand side of~\eqref{eq:Kmot} is simply given by $G_0(Z_{12})\otimes k$. Following~\cite[Definition~3.1]{Ebe24a}, we say that a stack $Z$ has \emph{property (R)} if its reduced $G$-theory is concentrated in degree $0$, that is, if
\[
G(Z)\otimes_{K(k)}k\simeq G_0(Z)\otimes k.
\]

\subsection{Springer data}\label{sec:datum}
Many algebras in geometric representation theory arise as convolution algebras attached to proper maps to a fixed base. For example, the Springer resolution of the nilpotent cone yields the group algebra of the Weyl group and the affine Hecke algebra, see~\cite{Spr78,KL87,CG97}, and the Bott--Samelson resolutions of Schubert varieties yield Soergel bimodules, see~\cite{Soe90,Soe00}. We refer to~\cite{Sau13} for an overview of such Springer theories, and to~\cite{ES22,Ebe22} for a motivic point of view. We use the following general setup.

\begin{definition}\label{def:datum}
Let $X\in\Stk$ be smooth. A \emph{Springer datum} $\cY$ over $X$ is a family of proper representable maps $\pi_i\colon Y_i\to X$, $i\in I$, from smooth stacks $Y_i\in\Stk$. We put $Z_{ij}=Y_i\times_XY_j$. The datum is \emph{linearly reductive} if all $\pi_i$ are maps in $\Stk^{\lr,\qp}$, see Section~\ref{sec:conventions}.
\end{definition}

\subsection{Kernels}\label{sec:kernels}
Integral kernels are a basic tool to describe functors between categories of perfect complexes on stacks, see for example~\cite{BFN10}. Since the fibre products in this paper are in general singular, perfect complexes do not suffice, and we use the version for coherent sheaves of Ben-Zvi, Nadler and Preygel~\cite{BNP17a}, which we now recall.

Let $\cY$ be a Springer datum over $X$. Then $\Perf(X)$ is a commutative algebra in $\Catp_k$, and we denote by $\twoPerf(X)=\Mod_{\Perf(X)}$ the $2$-category of categories over $X$. For a map $\pi\colon Y\to X$, the category $\Perf(Y)$ is an object of $\twoPerf(X)$ via $\pi^*$.

We denote by $p_1\colon Z_{ij}\to Y_i$ and $p_2\colon Z_{ij}\to Y_j$ the projections. A kernel $\cK\in\Coh(Z_{ij})$ defines a $\Perf(X)$-linear functor $\Phi_\cK\colon\Perf(Y_i)\to\Perf(Y_j)$ by $\Phi_\cK(F)=p_{2*}(p_1^*F\otimes\cK)$.

\begin{theorem}[{\cite[Theorem~1.1.3]{BNP17a}}]\label{thm:BNP}
The functor $\cK\mapsto\Phi_\cK$ is an equivalence
\[
\Coh(Z_{ij})\xrightarrow{\ \sim\ }\Fun^{\mathrm{ex}}_{\Perf(X)}(\Perf(Y_i),\Perf(Y_j)).
\]
\end{theorem}

Here we use that $\Coh(Y_j)=\Perf(Y_j)$, since $Y_j$ is smooth. Under these equivalences, composition of functors corresponds to the convolution of kernels
\[
\cK'\circ\cK=p_{il*}\big(p_{ij}^*\cK\otimes p_{jl}^*\cK'\big)\qquad\big(\cK\in\Coh(Z_{ij}),\ \cK'\in\Coh(Z_{jl})\big),
\]
where $p_{ij}$, $p_{jl}$ and $p_{il}$ are the projections of $Y_i\times_XY_j\times_XY_l$, and the identity functor corresponds to $\Delta_{i*}\cO_{Y_i}$ for the diagonal $\Delta_i\colon Y_i\to Z_{ii}$. In particular, $\Coh(Z_{ii})$ is a monoidal category under $\circ$. It is the convolution category of~\cite[Definition~3.15]{BCHN}, where convolution is defined with $!$-pullbacks and the unit is $\Delta_{i*}\omega_{Y_i}$. The two monoidal structures are identified by $\cK\mapsto\cK\otimes p_1^*\omega_{Y_i}^{-1}$.

To a Springer datum, we associate the following $2$-category.
\begin{definition}\label{def:E}
The \emph{Springer $2$-category} $\cE_\cY$ is the full sub-$2$-category of $\twoPerf(X)$ on the objects $\Perf(Y_i)$, $i\in I$, and their retracts. Here $\cC\in\twoPerf(X)$ is a retract of $\Perf(Y_i)$ if there are $\Perf(X)$-linear exact functors $u\colon\cC\to\Perf(Y_i)$ and $v\colon\Perf(Y_i)\to\cC$ with $v\circ u\simeq\id_\cC$. We write $i$ for $\Perf(Y_i)$, so that
\[
\Hom_\cE(i,j)=\Fun^{\mathrm{ex}}_{\Perf(X)}(\Perf(Y_i),\Perf(Y_j))\simeq\Coh(Z_{ij}).
\]
\end{definition}

Here the equivalence is Theorem~\ref{thm:BNP}, under which composition corresponds to convolution.

\subsection{Decategorification}\label{sec:decat}
The Springer $2$-category categorifies the classical convolution algebras $G_0(Z_{ii})$ and their bimodules $G_0(Z_{ij})$ of~\cite{CG97}. We now recover these algebras, as well as their analogues in Hochschild homology, by decategorification.

For this, we apply a lax monoidal functor $\mathsf L\colon\Catp_k\to\mathcal V$ to the Hom categories between the objects $i\in I$ of $\cE_\cY$. Changing the enrichment along $\mathsf L$, see~\cite[Lemma~4.3.9]{GH15}, yields a $\mathcal V$-enriched category $\mathsf L(\cE_\cY)$ with objects $I$, Hom objects $\mathsf L(\Coh(Z_{ij}))$ and composition induced by convolution.
We denote by $\Perf(\mathsf L(\cE_\cY))$ the thick subcategory of $\mathsf L(\cE_\cY)$-modules generated by $\mathsf L(\cE_\cY)$.

Since the Dennis trace map $\tr\colon K_r\to\HH$ is lax symmetric monoidal, it induces a $k$-linear functor $\tr\colon K_r(\cE_\cY)\to\HH(\cE_\cY)$, which is the identity on objects and the Dennis trace on Hom complexes, and an exact functor $\Perf(K_r(\cE_\cY))\to\Perf(\HH(\cE_\cY))$.

\subsection{Two realizations}\label{sec:realizations}
Both decategorifications via $K$-theory and Hochschild homology $K_r(\cE_\cY)$ and $\HH(\cE_\cY)$ can be realized geometrically. For Hochschild homology, this uses the loop space of $X$.

For a stack $Z$, we denote by $\cL Z=Z\times_{Z\times Z}Z$ its derived loop space. For example, for an algebraic group $H$ we have $\cL(\pt/H)\simeq H/H$. If $Z$ is smooth, there is an equivalence $\HH(\Perf(Z))\simeq\RG(\cL Z,\cO)$ by~\cite{BFN10}. Under this equivalence, the Dennis trace of a vector bundle $V$ is the function on $\cL Z$ which sends a loop to the trace of its monodromy on $V$, see~\cite{TV09}.

\begin{definition}\label{def:springer}
The \emph{coherent Springer sheaf} of $\pi_i$ is
\[
S_i=\cL\pi_{i*}\cO_{\cL Y_i}\simeq \cL\pi_{i*}\omega_{\cL Y_i}\in\Coh(\cL X),
\]
see~\cite[Definition~3.16]{BCHN}. We denote by $\Coh(\cL X)_\cY\subset\Coh(\cL X)$ the thick subcategory generated by the $S_i$, $i\in I$.
\end{definition}

The two descriptions of $S_i$ agree since $Y_i$ is smooth, see~\cite[Lemma~3.12]{BCHN}, and $S_i$ is coherent since $\cL\pi_i$ is proper.

\begin{proposition}[{\cite[Theorem~3.25]{BCHN}}]\label{prop:HHE}
There is a fully faithful $k$-linear functor $\iota\colon\HH(\cE_\cY)\to\Coh(\cL X)$ with $\iota(i)=S_i$. On Hom complexes it is given by equivalences $\HH(\Coh(Z_{ij}))\simeq\Hom_{\Coh(\cL X)}(S_i,S_j)$. In particular $\Perf(\HH(\cE_\cY))\simeq\Coh(\cL X)_\cY$.
\end{proposition}
To obtain this, we apply~\cite[Theorem~3.25]{BCHN} to the maps $\bigsqcup_{i\in F}Y_i\to X$ for finite subsets $F\subset I$, which gives functors compatible with inclusions.

For the $K$-theoretic side, let $\cY$ be linearly reductive. We call the thick subcategory $\DK_r(X)_\cY\subset\DK_r(X)$ generated by the objects $\pi_{i*}\un$, $i\in I$, the category of \emph{Springer $K$-motives}.

\begin{proposition}\label{prop:formal}
Suppose that every $Z_{ij}$ has property (R). Then the full subcategory of $\DK_r(X)$ on the objects $\pi_{i*}\un$ and the category $K_r(\cE_\cY)$ are both equivalent to the $k$-linear category $K_0(\cE_\cY)\otimes k$. The equivalences are the identity on objects and are given by~\eqref{eq:Kmot} on Hom spaces. In particular there are equivalences $\DK_r(X)_\cY\simeq\Perf(K_r(\cE_\cY))\simeq\Perf(K_0(\cE_\cY)\otimes k)$.
\end{proposition}

\begin{proof}
By property (R) and~\eqref{eq:Kmot}, the Hom complexes of both categories are given by $G_0(Z_{ij})\otimes k$ in degree $0$. Hence both categories are equivalent to their homotopy categories, which are $K_0(\cE_\cY)\otimes k$ by Section~\ref{sec:Kmot} and the discussion after Theorem~\ref{thm:BNP}. In particular, we do not need that the equivalences~\eqref{eq:Kmot} are compatible with higher coherences. The last statement follows by extending to $\Perf$, since $\DK_r(X)$ is stable and idempotent complete.
\end{proof}

This is the formality theorem of~\cite[Theorem~3.9]{Ebe24a}.

\subsection{The Chern character}\label{sec:Chdef}
We can now define the categorical Chern character. For this, let $\cY$ be linearly reductive, and suppose that every $Z_{ij}$ has property (R).

\begin{definition}\label{def:Ch}
The \emph{Chern character} is the exact $k$-linear functor
\[
\Ch\colon\DK_r(X)_\cY\simeq\Perf(K_r(\cE_\cY))\xrightarrow{\ \tr\ }\Perf(\HH(\cE_\cY))\simeq\Coh(\cL X)_\cY,
\]
where the equivalences are those of Propositions~\ref{prop:formal} and~\ref{prop:HHE}.
\end{definition}

By construction, $\Ch$ sends $\pi_{i*}\un$ to $S_i$, and on Hom spaces between these objects it is given by the composite
\[
G_0(Z_{ij})\otimes k\simeq K_r(\Coh(Z_{ij}))\xrightarrow{\ \tr\ }\HH(\Coh(Z_{ij}))\xrightarrow{\ \iota\ }\Hom_{\Coh(\cL X)}(S_i,S_j).
\]
In particular, we obtain the following criterion.
\begin{corollary}\label{cor:Chff}
The functor $\Ch$ is fully faithful if and only if the Dennis trace map $\tr\colon K_r(\Coh(Z_{ij}))\to\HH(\Coh(Z_{ij}))$ is an equivalence for all $i,j\in I$. In this case $\Ch\colon\DK_r(X)_\cY\to\Coh(\cL X)_\cY$ is an equivalence.
\end{corollary}

\section{The Hecke \texorpdfstring{$2$}{2}-category}\label{sec:hecke}
In this section, we apply the constructions of Section~\ref{sec:chern} to the Bott--Samelson datum, whose Springer $2$-category is the Hecke $2$-category, and show that its Chern character is an equivalence, see Theorem~\ref{thm:Ch}.

\subsection{The Bott--Samelson datum}\label{sec:bs}
We now specialize to the Bott--Samelson varieties of Section~\ref{sec:bsvar}. Let $X=B\backslash G/B$, and for an expression $z=(s_1,\dots,s_n)$ let $Y_z=B\backslash\BS_z$ and let $\pi_z\colon Y_z\to X$ be the map induced by $m_z$. With $P_i=P_{s_i}$, we have
\[
X\simeq\pt/B\times_{\pt/G}\pt/B,\qquad Y_z\simeq\pt/B\times_{\pt/P_1}\pt/B\times_{\pt/P_2}\cdots\times_{\pt/P_n}\pt/B,
\]
with $n+1$ factors $\pt/B$, and $\pi_z$ is induced by the first and the last factor. In particular, concatenation of expressions corresponds to $Y_{zz'}\simeq Y_z\times_{\pt/B}Y_{z'}$. For characters $\mu$ and $\nu$ of $B$, let $L_{\mu,\nu}$ be the line bundle on $X$ given by $\mu$ on the first and $\nu$ on the second factor $\pt/B$.

The maps $\pi_x$, for all expressions $x$, together with $\id_X$, form a Springer datum over $X$, which we call the \emph{Bott--Samelson datum} $\BS$. It is linearly reductive. For expressions $x,y$ we put $Z_{xy}=Y_x\times_XY_y$.

\begin{definition}\label{def:hecke}
The \emph{Hecke $2$-category} $\cE_\BS$ is the Springer $2$-category of the Bott--Samelson datum. Its objects are the categories $\Perf(Y_x)$ over $X$, which we denote by the expressions $x$, and their retracts. So $\Hom_{\cE_\BS}(x,y)\simeq\Coh(Z_{xy})$, with composition given by convolution of kernels.
\end{definition}

\begin{remark}\label{rem:unit}
Including $\id_X$ in the Bott--Samelson datum does not change $\cE_\BS$. To see this, let $x_0$ be a reduced expression for the longest element of $W$. Since $m_{x_0}$ is birational and $G/B$ is smooth, we have $Rm_{x_0*}\cO=\cO$. So by the projection formula, $\pi_{x_0}^*$ and $\pi_{x_0*}$ are $\Perf(X)$-linear with $\pi_{x_0*}\pi_{x_0}^*\simeq\id$, and $\Perf(X)$ is a retract of $\Perf(Y_{x_0})$.
\end{remark}

\begin{corollary}\label{cor:bsR}
For expressions $x,y$, the stacks $Z_{xy}$, $Y_x$ and $X$ have property (R). The Dennis trace maps of $\Coh(Z_{xy})$ are equivalences of free $R$-modules of rank $|\Sigma_{xy^{\op}}|$, and those of $\Perf(Y_x)$ and $\Perf(X)$ are equivalences of complexes concentrated in degree $0$.
\end{corollary}

\begin{proof}
By Lemma~\ref{lem:concat}, we have $Z_{xy}\simeq B\backslash F_{xy^{\op}}$, since $Y_x$, $Y_y$ and $X$ are the quotients of $\BS_x$, $\BS_y$ and $G/B$ by $B$. Under this equivalence, the projection $B\backslash F_{xy^{\op}}\to\pt/B$ corresponds to the map $Z_{xy}\to X\to\pt/B$, where the last map is the first factor. So the statements for $Z_{xy}$ follow from Theorem~\ref{thm:trace}. By Remark~\ref{rem:unit}, they imply those for $Y_x$ and $X$, since property (R) passes to retracts and the Dennis trace map is natural.
\end{proof}

\subsection{The two decategorifications}\label{sec:bsKmot}
For an expression $x$, let $E_x=\pi_{x*}\un\in\DK_r(X)$ be the Bott--Samelson $K$-motive, see~\cite{EE26b}. The \emph{$K$-motivic Hecke category} is the thick subcategory $\DK_r(X)_\BS$ of $\DK_r(X)$ generated by the $E_x$, see~\cite{EE26a,EE26b}. In fact, the category $\DK_r(X)_\BS$ can also be described as the subcategory of objects whose restrictions to the Bruhat cells lie in the thick subcategories generated by the unit objects on these cells.

Its \emph{pure objects} are the direct summands of finite sums of the $E_x$, and they form the additive category $\DK_r(X)_\BS^{\mathrm{pure}}$.

The $K$-motivic Hecke category is the decategorification of $\cE_\BS$ via $K$-theory: since all fibre products of $\BS$ have property (R) by Corollary~\ref{cor:bsR}, Proposition~\ref{prop:formal} gives equivalences
\[
\DK_r(X)_\BS\simeq\Perf(K_r(\cE_\BS))\simeq\Perf(K_0(\cE_\BS)\otimes k),
\]
under which $E_x$ corresponds to $x$ and $\un_X$ to $\Perf(X)$, and $\Hom(E_x,E_y)=G_0(Z_{xy})\otimes k$ is concentrated in degree $0$.

By Proposition~\ref{prop:HHE}, the decategorification of $\cE_\BS$ via Hochschild homology is realized by the coherent Springer sheaves on the loop space of $X$, which we now describe. Let $\Gt=G\times^BB$ be the multiplicative Grothendieck--Springer resolution, and for a parabolic subgroup $P\supset B$ let $\Gt_P=G\times^PP$. Then $\cL(\pt/B)\simeq\Gt/G$ and $\cL(\pt/P)\simeq\Gt_P/G$. Since $\cL$ preserves fibre products, we obtain
\[
\cL X\simeq\St_G/G,\qquad\St_G=\Gt\times_G\Gt,
\]
and for an expression $z=(s_1,\dots,s_n)$
\[
\cL Y_z\simeq\St_z/G,\qquad\St_z=\Gt\times_{\Gt_{P_1}}\Gt\times_{\Gt_{P_2}}\cdots\times_{\Gt_{P_n}}\Gt,
\]
with $n+1$ factors $\Gt$. Here all fibre products are derived, and $\cL\pi_z$ is induced by the first and the last factor. We call $\St_G/G$ the \emph{Steinberg stack} following~\cite{BN07}.

The coherent Springer sheaf of $\id_X$ is $\cO_{\St_G/G}$, and those of the $\pi_z$ are
\[
S_z=\cL\pi_{z*}\cO_{\cL Y_z}\in\Coh(\St_G/G).
\]
The map $\St_\varnothing=\Gt\to\St_G$ is the diagonal of $\Gt$ over $G$, which is a closed embedding since $\Gt\to G$ is proper. So $S_\varnothing=\cO_\Delta$ for the diagonal $\Delta=\Gt\subset\St_G$.

\begin{definition}\label{def:LSBim}
\emph{Loop Soergel bimodules} are the direct summands of finite sums of the $S_x$. They form the additive category $\LSBim\subset\Coh(\St_G/G)$, which generates $\Coh(\St_G/G)_\BS$, since $\cO_{\St_G/G}$ is a direct summand of $S_{x_0}$ by Remark~\ref{rem:unit}.
\end{definition}

So Proposition~\ref{prop:HHE} gives an equivalence $\Perf(\HH(\cE_\BS))\simeq\Coh(\St_G/G)_\BS$, under which $x$ corresponds to $S_x$, and $\Hom(S_x,S_y)\simeq\HH(\Coh(Z_{xy}))$. We arrive at the following.
\begin{theorem}\label{thm:Ch}
The Chern character of Definition~\ref{def:Ch} is an equivalence
\[
\Ch\colon\DK_r(X)_\BS\xrightarrow{\ \sim\ }\Coh(\St_G/G)_\BS,\qquad E_x\longmapsto S_x,\quad\un_X\longmapsto\cO_{\St_G/G}.
\]
It restricts to an equivalence $\DK_r(X)_\BS^{\mathrm{pure}}\simeq\LSBim$, and $\Hom(S_x,S_y[i])=0$ for $i\neq0$.
\end{theorem}

\begin{proof}
By Corollary~\ref{cor:bsR}, all fibre products of $\BS$ have property (R), and all their Dennis trace maps are equivalences. So the first statement is Corollary~\ref{cor:Chff}, and the second follows since $\Ch$ sends $E_x$ to $S_x$. The vanishing follows from Theorem~\ref{thm:trace}, since $\Hom(S_x,S_y)\simeq\HH(\Coh(Z_{xy}))$ by Proposition~\ref{prop:HHE}.
\end{proof}

\section{Soergel's functor}\label{sec:soergel}
In this section, we show that $\chi$ is the affinization of the Steinberg stack, and factor Soergel's functor through the Chern character.

\subsection{The affinization of the Steinberg stack}\label{sec:bsSoergel}
We first describe the equivalence $\iota$ of Proposition~\ref{prop:HHE} for $\id_X$, and fix a convention for the points of $\cL X$. This is needed to describe the Chern character in terms of the eigenvalues of loops. On $\End(\un_X)=K_0(X)\otimes k$, the Chern character is given by the Dennis trace map of $\Perf(X)$, followed by $\iota\colon\HH(\Perf(X))\simeq\End(\cO_{\cL X})=\RG(\cL X,\cO)$. The map $\iota$ can be described as follows.
\begin{lemma}\label{lem:iotaid}
The map $\iota$ is an isomorphism of rings. For a vector bundle $V$ on $X$, it sends $\tr(V)$ to the trace of the tautological automorphism of $p^*V$, where $p\colon \cL X\to X$ is the projection.
\end{lemma}

\begin{proof}
Since $\iota$ is a functor, it is compatible with composition. For $\pi=\id_X$, composition is the tensor product on $\Perf(X)$, and on $\End(\cO_{\cL X})$ it is multiplication of functions. So $\iota$ is an isomorphism of rings. Moreover, for $\pi=\id_X$ the map $\iota$ is the identification $\HH(\Perf(X))\simeq\RG(\cL X,\cO)$ of Section~\ref{sec:realizations}, see~\cite[Example~3.8]{BCHN}, so the second statement is the description of the Dennis trace recalled there.
\end{proof}

\begin{convention}\label{conv:loops}
We write points of $\cL X$ as pairs $(x,\gamma)$ of a point $x$ of $X$ and an automorphism $\gamma$ of $x$, such that the tautological automorphism of $p^*V$ at $(x,\gamma)$ is the action of $\gamma$ on $V_x$. By Lemma~\ref{lem:iotaid}, $\iota$ then sends $\tr(V)$ to the function $(x,\gamma)\mapsto\operatorname{tr}(\gamma\,|\,V_x)$. For a torus $T$, this fixes the identification $\cL(\pt/T)\simeq T\times(\pt/T)$ under which $\iota(\tr(k_\mu))=e^\mu$.
\end{convention}

Now consider the map
\[
\chi\colon\St_G/G\to T\times_{T/W}T,
\]
which sends a group element together with two Borel subgroups containing it to its images in the two copies of $T$. Via $\chi$, all coherent sheaves on the Steinberg stack are modules over $\cO(T\times_{T/W}T)=R\otimes_{R^W}R$. We call the actions of the two factors $R$ the left and right \emph{eigenvalue actions}.

The eigenvalue actions are related to the Chern character by the diagram of rings
\begin{equation}\label{eq:eigen}
\begin{tikzcd}
K_0(X)\otimes k\arrow[r,"\tr"] & \HH(\Perf(X))\arrow[r,"\iota"] & \RG(\St_G/G,\cO)\\
R\otimes_{R^W}R\arrow[u]\arrow[rr,equal] & & \cO(T\times_{T/W}T)\arrow[u,"\chi^*"']
\end{tikzcd}
\end{equation}
where the left vertical map sends $e^\mu\otimes e^\nu$ to $[L_{\mu,\nu}]$. It commutes, since $\iota$ sends the Dennis trace of $[L_{\mu,\nu}]$ to $\chi^*(e^\mu\otimes e^\nu)$ by Convention~\ref{conv:loops}.

\begin{proposition}\label{prop:affinization}
The map $\chi$ is the affinization of $\St_G/G$, that is, $\chi^*$ is an isomorphism. Moreover, $\chi_*$ sends $\Coh(\St_G/G)$ to $\Coh(T\times_{T/W}T)$.
\end{proposition}

\begin{proof}
In~\eqref{eq:eigen}, the left vertical map is an isomorphism by~\cite[Chapter~6]{CG97}, since the derived subgroup of $G$ is simply connected. The Dennis trace map is an isomorphism by Corollary~\ref{cor:bsR}, and $\iota$ is a ring isomorphism by Lemma~\ref{lem:iotaid}. Hence $\chi^*$ is an isomorphism as well. In particular, $\RG(\St_G/G,\cO)$ is concentrated in degree $0$.

For the second statement, note that $\St_G/G\to G/G$ is proper, and that taking $G$-invariants preserves finite generation over $\cO(G)^G=R^W$.
\end{proof}

\subsection{Soergel's functor and convolution}\label{sec:convolution}
The $K$-theoretic version of Soergel's functor $\bH$ is the functor
\[
\bK=\Hom_{\DK_r(X)}(\un_X,-)
\]
from $\DK_r(X)_\BS$ to $R\otimes_{R^W}R$-modules, where
\[
R\otimes_{R^W}R\simeq K_0(X)\otimes k=\End(\un_X)
\]
acts by precomposition. The functor $\bK$ is fully faithful on pure objects, and its image is the category $\KSBim$ of $K$-theory Soergel bimodules, see~\cite[Theorem~4.4]{Ebe24b}.

We write $\star$ for convolution on $\DK_r(X)_\BS$, see~\cite[Section~4.2]{EE26b}, and on $\Coh(\St_G/G)$, where it is given by
\[
F\star F'=p_{13*}\big(p_{12}^*F\otimes p_{23}^*F'\big)
\]
for the projections $p_{ij}$ from $\St_G\times_{\Gt}\St_G=\Gt\times_G\Gt\times_G\Gt$. This preserves bounded coherent sheaves: $p_{12}^*F\otimes p_{23}^*F'$ is the pullback of $F\boxtimes F'$ along a base change of the diagonal of $\Gt$, which is a regular embedding since $\Gt$ is smooth, and $p_{13}$ is proper. The units are $\delta=E_\varnothing$ and $\cO_\Delta=S_\varnothing$. Since $\St_{xy}\simeq\St_x\times_{\Gt}\St_y$, see Section~\ref{sec:bsKmot}, we have $S_x\star S_y\simeq S_{xy}$, and similarly $E_x\star E_y\simeq E_{xy}$.

Combining these results, we arrive at the following.
\begin{theorem}\label{thm:main}
There is a commutative diagram of $R\otimes_{R^W}R$-linear functors
\[
\begin{tikzcd}[column sep=large]
\DK_r(X)_\BS^{\mathrm{pure}}\arrow[r,"\Ch","\sim"']\arrow[d,hook] & \LSBim\arrow[r,"\chi_*","\sim"']\arrow[d,hook] & \KSBim\arrow[d,hook]\\
\DK_r(X)_\BS\arrow[r,"\Ch","\sim"'] & \Coh(\St_G/G)_\BS\arrow[r,"\chi_*"] & \Coh(T\times_{T/W}T)
\end{tikzcd}
\]
whose rows compose to Soergel's functor $\bK$. Moreover, $\Ch$ is monoidal for convolution, with $\Ch(\delta)\simeq\cO_\Delta$.
\end{theorem}

\begin{proof}
\emph{Factorization.} By Theorem~\ref{thm:Ch} and Proposition~\ref{prop:affinization}, the functor $\Ch$ induces natural isomorphisms
\[
\theta_M\colon\bK(M)=\Hom(\un_X,M)\xrightarrow{\ \sim\ }\Hom(\cO_{\St_G/G},\Ch(M))=\chi_*\Ch(M).
\]
They are $R\otimes_{R^W}R$-linear, since $\Ch$ is given by $\iota\circ\tr$ on $\End(\un_X)$, see~\eqref{eq:eigen}. So the rows compose to $\bK$. Since $\bK$ and $\Ch$ restrict to equivalences from the pure objects to $\KSBim$ and $\LSBim$, the functor $\chi_*$ restricts to an equivalence $\LSBim\simeq\KSBim$.

\emph{Linearity.} Let $a\in R\otimes_{R^W}R$. Under $\theta_M$, both $\Ch(a\cdot\id_M)$ and $a\cdot\id_{\Ch(M)}$ induce precomposition with $a$ on $\bK(M)$. As $\chi_*$ is faithful on $\LSBim$, they agree for pure $M$, and hence for all $M$, see Section~\ref{sec:decat}.

\emph{Monoidality.} Pullback and multiplication of functions make $\chi_*$ lax monoidal, with maps
\[
\ell\colon\chi_*F\otimes_R\chi_*F'\to\chi_*(F\star F'),
\]
where $R$ acts on $\chi_*F$ through the right and on $\chi_*F'$ through the left eigenvalue action. For $F=S_x$ and $F'=S_y$, the map $\ell$ is induced by $\Perf(Y_x)\otimes_{\Perf(\pt/B)}\Perf(Y_y)\simeq\Perf(Y_{xy})$~\cite{BFN10} on Hochschild homology. The lax monoidal Dennis trace identifies it with the exterior product
\[
K^T_0(\BS_x)\otimes_RK^T_0(\BS_y)\to K^T_0(\BS_{xy}),
\]
tensored with $k$, which is an isomorphism by~\cite{Ebe24b}. So $\ell$ is an isomorphism on $\LSBim$, and $\chi_*$ restricts to a monoidal equivalence $\LSBim\simeq\KSBim$. Since $\bK$ is monoidal on pure objects by~\cite[Theorem~4.21]{EE26b}, the isomorphisms $\theta$ make $\Ch\simeq\chi_*^{-1}\circ\bK$ a monoidal functor $\DK_r(X)_\BS^{\mathrm{pure}}\to\LSBim$.

It remains to extend this to all objects. By Proposition~\ref{prop:formal} and Theorem~\ref{thm:Ch}, $\DK_r(X)_\BS^{\mathrm{pure}}$ and $\LSBim$ have Hom complexes concentrated in degree $0$. So they are ordinary $k$-linear monoidal categories, and $\DK_r(X)_\BS\simeq\Perf(\DK_r(X)_\BS^{\mathrm{pure}})$ and $\Coh(\St_G/G)_\BS\simeq\Perf(\LSBim)$. As convolution is exact in each variable, these are monoidal equivalences, since $\Perf$ is a symmetric monoidal left adjoint.
Hence $\Ch$ is monoidal. Finally, $\Ch(\delta)=S_\varnothing=\cO_\Delta$.
\end{proof}

\printbibliography

\end{document}